\documentclass[11pt,reqno]{amsart}
\usepackage[T1]{fontenc}
\usepackage{lmodern}
\usepackage{amsmath,amssymb,amsthm,mathtools}
\usepackage[protrusion=true,expansion=false]{microtype}
\usepackage[margin=1.15in]{geometry}
\usepackage{xcolor}
\usepackage[colorlinks=true,linkcolor=blue,citecolor=blue,urlcolor=blue]{hyperref}
\hypersetup{
	pdftitle={Pointwise and L1 Talenti comparisons for Robin problems in higher dimensions},
	pdfauthor={},
	pdfsubject={Schwarz rearrangement for the Poisson equation with Robin boundary conditions},
	pdfkeywords={Robin boundary condition, torsion function, Schwarz rearrangement, Talenti comparison}
}

\newtheorem{theorem}{Theorem}[section]
\newtheorem{lemma}[theorem]{Lemma}
\newtheorem{proposition}[theorem]{Proposition}
\newtheorem{corollary}[theorem]{Corollary}
\theoremstyle{remark}
\newtheorem{remark}[theorem]{Remark}
\numberwithin{equation}{section}
\newcommand{\R}{\mathbb{R}}
\newcommand{\dx}{\,\mathrm dx}
\newcommand{\ds}{\,\mathrm ds}
\newcommand{\dS}{\,\mathrm dS}
\DeclareMathOperator{\dist}{dist}
\DeclareMathOperator{\Tr}{Tr}
\DeclareMathOperator{\tr}{tr}
\DeclareMathOperator{\supp}{supp}
\allowdisplaybreaks[1]
\title[Pointwise and $L^1$ Talenti comparisons for Robin problems]
{Pointwise and $L^1$ Talenti comparisons for Robin problems\\ in higher dimensions}
\author{Qinfeng Li}
\address{School of Mathematics, Hunan University, Changsha, P.R. China.}
\email{liqinfeng1989@gmail.com}
\author{Xing Wang}
\address{School of Mathematics, Hunan University, Changsha, P.R. China.}
\email{xingwang@hnu.edu.cn}
\author{Hang Yang}
\address{School of Mathematics, Hunan University, Changsha, P.R. China.}
\email{hangyang0925@gmail.com}

\begin{document}
	
	\begin{abstract}
		Let $\Omega\subset\R^n$, $n\geq3$, be a bounded Lipschitz open set
		and let $\beta>0$. We prove that the Schwarz rearrangement
		$u^\sharp$ of the Robin torsion function $u$ satisfies
		$u^\sharp\le v$ almost everywhere on the equal-volume ball $B_R$,
		where $v$ is its Robin torsion function. Equality almost everywhere
		holds if and only if $\Omega$ is a ball.
		By duality, we deduce the $L^1$ comparison between the Robin
		solutions for any nonnegative $f\in L^2(\Omega)$ on $\Omega$
		and its Schwarz rearrangement $f^\sharp$ on $B_R$.
		The pointwise and the $L^1$ torsion comparison results give
		affirmative answers to Open Problem~2 (pointwise) and Open Problem~1 (the $L^1$ comparison), of
		Alvino, Nitsch and Trombetti in \emph{Comm. Pure Appl. Math.}
		\textbf{76} (2023) 585--603 \cite{ANT}. 
	\end{abstract}
	
	\maketitle
	
	\section{Introduction}\label{sec:intro}
	Let $\Omega\subset\R^n$ ($n\ge2$) be a nonempty bounded open set
	with Lipschitz boundary, and let $B_R$ be the ball centred
	at the origin with
	$|B_R|=|\Omega|$, where $R=(|\Omega|/\omega_n)^{1/n}$ and
	$\omega_n=|B_1|$.
	Talenti \cite{Talenti} established a seminal comparison theorem for
	the solutions of the Dirichlet problems
	\begin{align*}
		\begin{cases}
			-\Delta u=f & \text{in }\Omega,\\
			u=0 & \text{on }\partial\Omega,
		\end{cases}
		\qquad
		\begin{cases}
			-\Delta v=f^\sharp & \text{in }B_R,\\
			v=0 & \text{on }\partial B_R,
		\end{cases}
	\end{align*}
	where $f\in L^p(\Omega)$ is nonnegative, with $p=2n/(n+2)$
	if $n>2$ and $p>1$ if $n=2$, and the superscript $\sharp$
	denotes the Schwarz rearrangement. More precisely, Talenti proved that
	\[
	u^\sharp(x)\le v(x)\qquad\text{for a.e. }x\in B_R.
	\]
	In particular, for the torsion problem $f\equiv1$, the comparison reads
	\begin{equation}\label{eq:talenti}
		u^\sharp(x)\le\frac{R^2-|x|^2}{2n}
		\qquad\text{for a.e. }x\in B_R.
	\end{equation}
	
	Talenti's comparison theorem facilitates the derivation of a priori
	estimates by reducing the problem to a radially symmetric one. It also has
	important consequences in spectral theory and shape optimization. In particular, it yields
	the Saint--Venant inequality for torsional rigidity and provides
	an alternative proof of the Faber--Krahn inequality for the first
	Dirichlet eigenvalue. Comparison via rearrangement has also proved effective in the study of
	semilinear elliptic equations \cite{ALT1986} and has been extended
	to more general elliptic and parabolic problems \cite{ALT,Talenti79}.
	Beyond Schwarz symmetrization, comparison results based on Steiner
	symmetrization were established in \cite{ALT1991,ATDL1996}.
	For a systematic treatment of rearrangement methods and their
	applications, we refer to \cite{Bandle,KawohlBook,Kesavan,Talenti85}.
	
	It is then natural to ask whether analogous results hold under Robin boundary
	conditions. Unlike in the Dirichlet case, the boundary of a superlevel set
	$\{x\in\Omega:u(x)>t\}$ may intersect $\partial\Omega$ even when $t>\inf_{\Omega} u$.
	The coarea formula applied in $\Omega$ therefore need not account for
	the entire perimeter of the superlevel set, which prevents a direct
	application of Talenti's argument.
	
	Alvino, Nitsch and Trombetti \cite{ANT} established several sharp
	comparison results for elliptic equations with Robin boundary
	conditions. Here $u$ and $v$ solve
	\begin{align*}
		\begin{cases}
			-\Delta u=f & \text{in }\Omega,\\
			\partial_\nu u+\beta u=0 & \text{on }\partial\Omega,
		\end{cases}
		\qquad
		\begin{cases}
			-\Delta v=f^\sharp & \text{in }B_R,\\
			\partial_\nu v+\beta v=0 & \text{on }\partial B_R,
		\end{cases}
	\end{align*}
	respectively, where $\beta>0$ is a constant, $\nu$ is the unit outer normal, and $f\in L^{2}(\Omega)$ is nonnegative.
	They proved that
	\[
	\|u\|_{L^{p,1}(\Omega)}
	\leq\|v\|_{L^{p,1}(B_R)},
	\qquad 0<p\leq\frac{n}{2n-2},
	\]
	and
	\[
	\|u\|_{L^{2p,2}(\Omega)}
	\leq\|v\|_{L^{2p,2}(B_R)},
	\qquad 0<p\leq\frac{n}{3n-4}.
	\]
	For $f\equiv1$, they obtained stronger results, including the
	pointwise comparison
	\[
	u^\sharp(x)\leq v(x)
	\qquad\text{for a.e. }x\in B_R
	\]
	when $n=2$, whereas for $n\geq3$ they obtained estimates
	\[
	\|u\|_{L^{p,1}(\Omega)}
	\leq\|v\|_{L^{p,1}(B_R)}
	\]
	and
	\[
	\|u\|_{L^{2p,2}(\Omega)}
	\leq\|v\|_{L^{2p,2}(B_R)}
	\]
	for all $0<p\leq n/(n-2)$. In particular, taking $p=1$ in the first inequality recovers
	the Saint--Venant inequality for Robin torsional rigidity,
	which was first established by Bucur and Giacomini
	\cite{BucurGiacominiFK, BucurGiacominiSV}.
	
	In contrast to the classical Dirichlet case, pointwise comparison
	under Robin boundary conditions does not hold in general:
	even the $L^\infty$ comparison may fail in dimension two and
	the $L^2$ comparison in dimension three
	\cite[Examples~1 and~2]{ANT}.
	Using variational methods, Li and Yang \cite[Section~4]{LiYang}
	further showed that, for a certain range of Robin parameters,
	pointwise comparison may fail even when $\Omega$ is a ball
	and $f$ is smooth, positive and strictly radially decreasing about a point that is arbitrarily close to, but distinct from, the centre of the ball. Whether pointwise comparison holds for $f\equiv1$ in dimensions
	$n\geq3$ was posed as an open problem in
	\cite[Open Problem~2]{ANT}.

	Following the work of Alvino, Nitsch and Trombetti~\cite{ANT},
	comparison results for Robin problems have been extended in various
	directions,
	including mixed boundary conditions~\cite{ACNT},
	weighted planar problems with variable Robin coefficients~\cite{ACNT23},
	and nonhomogeneous Neumann boundary conditions~\cite{CNT}.
	Related comparison results have also been established for the
	$p$-Laplacian~\cite{AGM}, the anisotropic Laplacian~\cite{Sannipoli},
	the Hermite operator in Gaussian space~\cite{CGNT},
	and problems on multiply connected domains with mixed
	Robin--Dirichlet boundary conditions~\cite{BS}.
	Rigidity and quantitative stability for such inequalities have
	also been investigated in~\cite{MP,ABCMP}.
	
	In the present paper, we focus on the pointwise comparison of
	Robin torsion functions. For a nonempty bounded open set
	$\Omega\subset\R^n$ with Lipschitz boundary and $\beta>0$,
	the Robin torsion function in $\Omega$, denoted by $u_{\beta, \Omega}$, is the unique weak solution to
	\begin{equation}\label{eq:robin}
		\begin{cases}
			-\Delta u=1 & \text{in }\Omega,\\
			\partial_\nu u+\beta u=0 & \text{on }\partial\Omega.
		\end{cases}
	\end{equation}
	Our main result is the following.
	
	\begin{theorem}\label{thm:main}
		Let $\Omega\subset\R^n$, $n\geq3$, be a nonempty bounded open set
		with Lipschitz boundary, and let $\beta>0$.
		Let $B_R$ be the ball centred at the origin with $|B_R|=|\Omega|$.
		Then
		\begin{equation}\label{eq:main}
			u_{\beta,\Omega}^\sharp(x)\leq u_{\beta,B_R}(x)
			\qquad\text{for a.e. }x\in B_R.
		\end{equation}
		Equality in \eqref{eq:main} for a.e.\ $x\in B_R$ holds if and only if
		$\Omega$ is a ball.
	\end{theorem}
	
	By the equimeasurability of Schwarz rearrangements,
	we immediately obtain the following sharp $L^p$ estimates.
	
	\begin{corollary}\label{cor:lp}
		Under the assumptions of Theorem~\ref{thm:main}, we have
		\[
		\|u_{\beta,\Omega}\|_{L^p(\Omega)}
		\leq
		\|u_{\beta,B_R}\|_{L^p(B_R)}
		\qquad\text{for every }p\in[1,\infty].
		\]
		Equality holds whenever $\Omega$ is a ball.
	\end{corollary}

	\begin{corollary}[$L^1$ comparison for nonnegative data]\label{cor:general-l1}
		Under the assumptions of Theorem~\ref{thm:main}, let
		$f\in L^2(\Omega)$ be nonnegative. Let $u_f$ and $v_{f^\sharp}$ be the
		weak solutions of $-\Delta u_f=f$ in $\Omega$ and
		$-\Delta v_{f^\sharp}=f^\sharp$ in $B_R$, respectively, both with
		homogeneous Robin boundary conditions with parameter $\beta$.
		Then
		\[
		\|u_f\|_{L^1(\Omega)}\leq \|v_{f^\sharp}\|_{L^1(B_R)}.
		\]
	\end{corollary}
	
	Theorem~\ref{thm:main} answers, in dimensions $n\geq3$, the question
	of pointwise comparison posed by
	Bucur and Giacomini
	\cite[Open Problem~1(B)]{BucurGiacominiSV}
	and subsequently raised by Alvino, Nitsch and Trombetti
	\cite[Open Problem~2]{ANT}. Corollary~\ref{cor:general-l1} answers
	Open Problem~1 of \cite{ANT}.

	To see why the argument of \cite{ANT} gives the pointwise comparison only in dimension two, let
	$u=u_{\beta,\Omega}$ and $\mu(t)=|\{x\in\Omega:u(x)>t\}|$.
	The key differential inequality in \cite[Eq.~(3.17)]{ANT}
	reads, for almost every $t>0$,
	\[
	n^2\omega_n^{2/n}\mu(t)^{(n-2)/n}
	\leq-\mu'(t)+b(t),
	\]
	where
	\[
	b(t)=\frac1\beta\int_{\partial\Omega\cap\{u>t\}}\frac1u\,dS.
	\]
	Dividing this inequality by $\mu(t)^{(n-2)/n}$, whenever $\mu(t)>0$,
	introduces the factor $\mu(t)^{-(n-2)/n}$ in the boundary term.
	In dimension two this factor is identically one, and the argument
	of \cite{ANT} yields pointwise comparison. In higher dimensions,
	however, the factor becomes unbounded as $\mu(t)\downarrow0$.
	The sharp estimate for $\int_0^\tau tb(t)\,dt$ in
	\cite[Lemma~3.5]{ANT} does not provide the corresponding estimate
	with this additional factor. The argument of \cite{ANT} instead
	yields comparison in Lorentz spaces for $p\leq n/(n-2)$.
	
	We remove the boundary term by replacing $u$ with a majorant $W$ defined
	on the whole of $\R^n$. This allows us to apply the coarea formula to the
	full superlevel sets of $W$. The proof is organised
	around the following reduction, made rigorous in
	Lemma~\ref{lem:reduction}: it is enough to construct a Lipschitz function
	$W:\R^n\to[0,\infty)$, vanishing at infinity, such that
	\begin{equation}\label{eq:threeconditions}
		u\le W\ \text{in }\Omega,\qquad
		-\Delta W\le1\ \text{in }\mathcal D'(\R^n),\qquad
		|\{W>m_\Omega\}|\le|\Omega| .
	\end{equation}
	
	Let us explain why \eqref{eq:threeconditions} implies the pointwise
	comparison. By equimeasurability, \eqref{eq:main} is equivalent to
	\[
	\mu(t)\le G_R(t)\qquad(t\ge0),\qquad
	G_R(t):=|\{u_{\beta,B_R}>t\}|,
	\]
	where $\mu(t)=|\{x\in\Omega:u(x)>t\}|$. Since $u\le W$, we have
	$\mu(t)\le\mu_W(t):=|\{W>t\}|$, so it suffices to bound $\mu_W$. Testing
	$-\Delta W\le1$ against the truncation of $W-t$, and combining the coarea
	formula with the Euclidean isoperimetric inequality, yields the
	differential inequality $F'(t)\le-2n$ for
	$F(t)=(\mu_W(t)/\omega_n)^{2/n}$ at almost every
	$t>m_\Omega$ with $\mu_W(t)>0$. The volume bound in
	\eqref{eq:threeconditions} gives $F(m_\Omega)\le R^2$ at the level
	$m_\Omega=R/(n\beta)=\min_{\overline B_R}u_{\beta,B_R}$.
	Integrating from $m_\Omega$ upward gives
	$\mu(t)\le\mu_W(t)\le G_R(t)$ for $t>m_\Omega$.
	For $0\le t\le m_\Omega$, we already have
	$\mu(t)\le|\Omega|=G_R(t)$.
	
	It remains to construct such a $W$. Of the three conditions in
	\eqref{eq:threeconditions}, the majorization $u\le W$ is built into the
	construction, while the two estimates $-\Delta W\le1$ and
	$|\{W>m_\Omega\}|\le|\Omega|$ require proof. For open sets with
	$C^{2,\alpha}$ boundary, we take
	\begin{equation}\label{eq:envelope}
		W(x)=\max_{y\in\overline\Omega}
		u(y)e^{-\beta|x-y|},\qquad x\in\R^n,
	\end{equation}
	which satisfies $u\le W$ (take $y=x$). First, we use the envelope $W_q$
	with rate $q<\beta$. The Robin condition forces every maximizer $y$ for
	$W_q(x)$ into the interior of $\Omega$. Translating $x$ and $y$ by the
	same vector leaves the exponential factor unchanged, so the mean value
	property of $z\mapsto u(z)+|z-y|^2/(2n)$ gives $-\Delta W_q\le1$.
	Letting $q\uparrow\beta$ yields $-\Delta W\le1$
	(Section~\ref{sec:majorant}). Second, the rate $\beta$ fixes the scale
	of the quadratic contact function in an ABP-type argument proving the
	volume bound: since $\{W>m_\Omega\}$ need not be contained in $\Omega$, we
	estimate the larger parallel set $\{W>m_\Omega\}+B_{\beta^{-1}}$ and prove
	\begin{equation}\label{eq:parallelintro}
		|\{W>m_\Omega\}+B_{\beta^{-1}}|\le|B_{R+\beta^{-1}}| .
	\end{equation}
	The Brunn--Minkowski inequality then gives
	$|\{W>m_\Omega\}|\le|\Omega|$ (Section~\ref{sec:volume}); the bound is
	attained when $\Omega=B_R$. Applying the comparison lemma gives the
	inequality for open sets with $C^{2,\alpha}$ boundary, and the general
	Lipschitz case follows by smooth approximation and the convergence of the
	Robin resolvents under domain perturbations. The equality case follows
	directly from the Robin boundary identity and the isoperimetric inequality.
	
	\textbf{Outline of the paper.} Section~\ref{sec:reduction} proves the comparison lemma used above. Section~\ref{sec:majorant} constructs the majorant $W$ for open sets with $C^{2,\alpha}$ boundary and establishes $-\Delta W\leq1$. Section~\ref{sec:volume} proves the volume bound, and Section~\ref{sec:lipschitz} extends the comparison to bounded Lipschitz open sets by smooth approximation and proves the corollaries.
	
	\section{Notation and a comparison lemma}\label{sec:reduction}
	
	Throughout the paper, unless otherwise specified,
	$\Omega\subset\R^n$ is a nonempty bounded open set with
	Lipschitz boundary, and $\beta>0$.
	We denote by $B_r$ the open ball of radius $r$ centred at the origin
	and by $\omega_n=|B_1|$ the volume of the unit ball.
	For a measurable set $E\subset\R^n$, we write $|E|$ for its
	Lebesgue measure and $P(E)$ for its perimeter.
	We set
	\begin{equation}\label{eq:constants}
		R=\left(\frac{|\Omega|}{\omega_n}\right)^{1/n},
		\qquad m_{\Omega}=\frac{R}{n\beta}.
	\end{equation}
	
	We write $u=u_{\beta,\Omega}$ and $v=u_{\beta,B_R}$ for the
	Robin torsion functions on $\Omega$ and $B_R$, respectively.
	By a weak solution of \eqref{eq:robin}, we mean a function
	$u\in H^1(\Omega)$ satisfying
	\begin{equation}\label{eq:weak}
		\int_\Omega\nabla u\cdot\nabla\varphi\dx
		+\beta\int_{\partial\Omega}u\varphi\dS
		=\int_\Omega\varphi\dx,
		\qquad \forall\varphi\in H^1(\Omega),
	\end{equation}
	where $dS$ denotes the surface measure and the boundary values
	are understood in the sense of traces.
	
	For a nonnegative measurable function $f$ on a measurable set
	$D\subset\R^n$, we denote its distribution function by
	\[
	\mu_f(t)=|\{x\in D:f(x)>t\}|,\qquad t\geq0.
	\]
	If $0<|D|<\infty$, the decreasing rearrangement of $f$ is defined by
	\[
	f^*(s)=\inf\{t\geq0:\mu_f(t)\leq s\},
	\qquad 0\leq s<|D|,
	\]
	and its Schwarz rearrangement is given by
	\[
	f^\sharp(x)=f^*(\omega_n|x|^n),\qquad x\in D^\sharp,
	\]
	where $D^\sharp$ is the ball centred at the origin with
	$|D^\sharp|=|D|$.
	By construction, $f$, $f^*$ and $f^\sharp$ are equimeasurable.
	
	The Robin torsion function on $B_R$ is explicitly given by
	\[
	v(x)=m_{\Omega}+\frac{R^2-|x|^2}{2n},
	\qquad x\in \overline{B_R}.
	\]
	In particular, $m_{\Omega}=\min_{\overline{B_R}}v$, and the distribution
	function of $v$ is
	\begin{equation}\label{eq:distribution}
		G_R(t):=\mu_v(t)
		=\omega_n\min\left\{
		R^n,[R^2-2n(t-m_{\Omega})]_+^{n/2}
		\right\},\qquad t\geq0,
	\end{equation}
	where $a_+=\max\{a,0\}$.
	By equimeasurability and the definition of decreasing
	rearrangements, the pointwise comparison \eqref{eq:main}
	is equivalent to
	\begin{equation}\label{eq:goal}
		\mu_u(t)\leq G_R(t)
		\qquad\text{for all }t\geq0.
	\end{equation}
	
	The following lemma reduces pointwise comparison to two estimates
	for a Lipschitz majorant $W$ on $\R^n$ vanishing at infinity: the
	distributional inequality $-\Delta W\leq1$ and an upper bound on the
	measure of one of its superlevel sets.
	
	\begin{lemma}\label{lem:reduction}
		Let $D\subset\R^n$, $n\geq2$, be a measurable set with
		$0<|D|<\infty$, and let $f:D\to[0,\infty)$ be measurable.
		For a given $a>0$, set
		\[
		\rho=\left(\frac{|D|}{\omega_n}\right)^{1/n},
		\qquad
		v_a(x)=a+\frac{\rho^2-|x|^2}{2n},
		\qquad x\in B_\rho.
		\]
		Suppose that there exists a Lipschitz function
		$W:\R^n\to[0,\infty)$ such that
		\begin{itemize}
			\item[(1)] $W\geq f$ a.e. in $D$ and $W(x)\to0$ as $|x|\to\infty$,
			\item[(2)] $ -\Delta W\leq1\quad\text{in }\mathcal D'(\R^n)$,
			\item[(3)] $ |\{W>a\}|\leq|D|$.
		\end{itemize}
		Then
		\[
		\mu_f(t)\leq\mu_{v_a}(t)
		\qquad\text{for all }t\geq0.
		\]
		Consequently,
		\[
		f^\sharp(x)\leq v_a(x)
		\qquad\text{for a.e. }x\in B_\rho.
		\]
	\end{lemma}
	
	\begin{proof}
		Set
		\[
		E_t=\{x\in\R^n:W(x)>t\},
		\qquad \mu(t)=|E_t|.
		\]
		Since $W$ vanishes at infinity, $E_t$ is bounded for every $t>0$.
		Moreover, $\mu$ is nonincreasing and right-continuous.
		
		For $0\leq t\leq a$, the desired inequality follows immediately from
		\[
		\mu_f(t)\leq|D|=\mu_{v_a}(t).
		\]
		Let $t>a$ and $h>0$. Testing the distributional inequality
		$-\Delta W\leq1$ with the nonnegative, compactly supported
		Lipschitz function
		\(
		\eta=\min\{(W-t)_+,h\}
		\),
		which is justified by smooth approximation, we obtain
		\begin{equation}\label{eq:band}
			\int_{\{t<W<t+h\}}|\nabla W|^2\dx
			=\int_{\R^n}\nabla W\cdot\nabla\eta\dx
			\leq\int_{\R^n}\eta\dx
			\leq h\mu(t).
		\end{equation}
		
		By the coarea formula, the Euclidean isoperimetric inequality
		for sets of finite perimeter \cite[Chapters~13 and~14]{Maggi},
		and the Cauchy--Schwarz inequality, we have
		\begin{align*}
			hn\omega_n^{1/n}\mu(t+h)^{1-1/n}
			&\leq\int_t^{t+h}P(E_s)\ds\\
			&=\int_{\{t<W<t+h\}}|\nabla W|\dx\\
			&\leq
			\left(\int_{\{t<W<t+h\}}|\nabla W|^2\dx\right)^{1/2}
			\left|\{t<W<t+h\}\right|^{1/2}\\
			&\leq
			\left(h\mu(t)[\mu(t)-\mu(t+h)]\right)^{1/2},
		\end{align*}
		where the last inequality follows from \eqref{eq:band} and
		\[
		|\{t<W<t+h\}|\leq\mu(t)-\mu(t+h).
		\]
		Squaring both sides and dividing by $h^2$ yields
		\[
		n^2\omega_n^{2/n}\mu(t+h)^{2-2/n}
		\leq\mu(t)\frac{\mu(t)-\mu(t+h)}{h}.
		\]
		Since $\mu$ is nonincreasing, it is differentiable almost
		everywhere. Letting $h\downarrow0$ at a point $t$ at which $\mu$
		is differentiable and $\mu(t)>0$, we obtain
		\[
		-\mu'(t)\geq
		n^2\omega_n^{2/n}\mu(t)^{(n-2)/n}.
		\]
		Equivalently, the function $F(t)=(\mu(t)/\omega_{n})^{2/n}$
		satisfies
		\begin{equation}\label{eq:F}
			F'(t)\leq-2n
			\qquad\text{for a.e. }t>a\text{ such that }\mu(t)>0.
		\end{equation}
		
		Fix $t>a$ with $\mu(t)>0$.
		Then $\mu(s)>0$ for every $s\in(a,t)$.
		Since $F$ is nonincreasing and right-continuous,
		Fatou's lemma applied to its nonnegative difference
		quotients gives
		\begin{align*}
			2n(t-a)
			&\leq\int_a^t-F'(s)\ds\\
			&\leq\liminf_{h\downarrow0}
			\int_a^t\frac{F(s)-F(s+h)}{h}\ds\\
			&=F(a)-F(t).
		\end{align*}
		Here the last equality follows from
		\[
		\int_a^t\frac{F(s)-F(s+h)}{h}\ds
		=
		\frac1h\int_a^{a+h}F(s)\ds
		-\frac1h\int_t^{t+h}F(s)\ds
		\]
		and the right-continuity of $F$.
		
		By assumption,
		\[
		F(a)\leq
		\left(\frac{|D|}{\omega_n}\right)^{2/n}
		=\rho^2.
		\]
		It follows that
		\[
		\mu(t)\leq
		\omega_n[\rho^2-2n(t-a)]_+^{n/2}
		=\mu_{v_a}(t).
		\]
		The same inequality holds trivially when $\mu(t)=0$.
		Since $W\geq f$ almost everywhere in $D$, we conclude that
		\[
		\mu_f(t)\leq\mu(t)\leq\mu_{v_a}(t)
		\qquad\text{for every }t>a.
		\]
		Together with the estimate for $0\leq t\leq a$, this proves
		the comparison of the distribution functions.
		The pointwise comparison follows from the definition of
		decreasing rearrangements and the radial monotonicity of $v_a$.
	\end{proof}
	
	Applying Lemma~\ref{lem:reduction} with $D=\Omega$, $f=u$ and $a=m_{\Omega}$, we see that the comparison in Theorem~\ref{thm:main} follows once we construct a nonnegative Lipschitz majorant $W$ of $u$ on $\R^n$, vanishing at infinity, satisfying \eqref{eq:threeconditions}. Since the majorization $u\le W$ is part of the construction, only the two estimates
	\begin{equation}\label{eq:keyestimates}
		-\Delta W\leq1\quad\text{in }\mathcal D'(\R^n),
		\qquad |\{W>m_{\Omega}\}|\leq|\Omega|.
	\end{equation}
	require proof. The first is proved in Section~\ref{sec:majorant} and the second in Section~\ref{sec:volume}, both for open sets with $C^{2,\alpha}$ boundary.

	\section[Construction of a majorant]{Construction of a majorant}
	\label{sec:majorant}
	
	We first construct a majorant $W$ of $u$ on $\R^n$ satisfying
	$-\Delta W\leq1$ in $\mathcal D'(\R^n)$, as required in
	\eqref{eq:keyestimates}.
	Throughout this section and the next, we assume that
	$\partial\Omega$ is of class $C^{2,\alpha}$ for some
	$\alpha\in(0,1)$. By classical elliptic regularity for
	oblique derivative problems \cite[Theorem~6.31]{GT},
	the Robin torsion function satisfies
	$u\in C^{2,\alpha}(\overline\Omega)$.
	Moreover, $u\geq0$ on $\overline\Omega$ by the maximum principle, and $u>0$ in $\Omega$ by the strong maximum principle.
	
	\begin{lemma}\label{lem:majorant}
		Let $\Omega\subset\R^n$, $n\geq2$, be a nonempty bounded
		open set with boundary of class $C^{2,\alpha}$ for some
		$\alpha\in(0,1)$, and let $\beta>0$.
		Let $u=u_{\beta,\Omega}$ be the Robin torsion function
		satisfying \eqref{eq:robin}. Define
		\begin{align}
			\label{eq:majorant}
			W(x)=\max_{y\in\overline\Omega}
			u(y)e^{-\beta|x-y|},
			\qquad x\in\mathbb{R}^n.
		\end{align}
		Then $W$ is a nonnegative Lipschitz function on $\mathbb{R}^n$
		such that $W\geq u$ on $\overline\Omega$ and
		$W(x)\to0$ as $|x|\to\infty$. Moreover,
		\begin{equation}\label{eq:subsolution}
			-\Delta W
			\leq e^{-\beta\dist(\cdot,\Omega)}
			\leq1
			\qquad\text{in }\mathcal D'(\mathbb{R}^n).
		\end{equation}
	\end{lemma}
	
	\begin{remark}[How the majorant is found]
		We explain how one arrives at \eqref{eq:majorant}. We need a function
		$W\ge u$ on $\Omega$ with $-\Delta W\le1$ on $\R^n$, and we also need
		to control the size of $\{W>m_\Omega\}$. To dominate $u$, we place a
		radial bump of height $u(y)$ at each $y\in\overline\Omega$ and take the
		upper envelope of these bumps:
		\[
		W(x)=\sup_{y\in\overline\Omega}u(y)\,\psi(|x-y|),
		\qquad \psi(0)=1,\ \psi\ \text{decreasing},
		\]
		so that $W\ge u$ holds automatically (take $y=x$).
		For the exponential profile $\psi(\rho)=e^{-q\rho}$, the triangle
		inequality ensures that after moving $y$ inward by a distance $h$,
		the kernel factor is at least $e^{-qh}$ times its original value.
		At a boundary
		maximizer $y$, the Robin condition gives
		$u(y-h\nu(y))=u(y)(1+\beta h+o(h))$. Thus the new product is at least the
		old one times $1+(\beta-q)h+o(h)$, which excludes boundary maximizers
		when $q<\beta$. Once $y$ is interior, translating $x$ and $y$ together
		keeps the kernel factor fixed and lets us use the spherical mean of $u$
		at $y$ to estimate $-\Delta W_q$. Since $W_q$ decreases as $q$ increases,
		we pass to the limit $q\uparrow\beta$ to obtain \eqref{eq:majorant}.
	\end{remark}
	
	\begin{proof}
		For $0<q\leq\beta$, define
		\[
		W_q(x)=\max_{y\in\overline\Omega}
		u(y)e^{-q|x-y|},
		\qquad x\in\R^n,
		\]
		so that $W=W_\beta$.
		Writing $M=\max_{\overline\Omega}u$, we observe that,
		for each $y\in\overline\Omega$, the function
		$x\mapsto u(y)e^{-q|x-y|}$ is $qM$-Lipschitz.
		Hence $W_q$ is also $qM$-Lipschitz. Moreover,
		\[
		0\leq W_q(x)\leq Me^{-q\dist(x,\Omega)}
		\qquad\text{for all }x\in\R^n,
		\]
		and, for $x\in\overline\Omega$, taking $y=x$ in the definition of $W_q$ gives
		$W_q\geq u$ on $\overline\Omega$.
		
		It remains to establish the distributional inequality
		\eqref{eq:subsolution}. To exclude boundary maximizers,
		we first fix $q\in(0,\beta)$.
		
		We claim that every maximizer in the definition of
		$W_q(x)$ belongs to $\Omega$. Suppose, on the contrary,
		that a maximum is attained at some $y\in\partial\Omega$.
		Since $W_q(x)>0$, we have $u(y)>0$.
		For sufficiently small $h>0$, the point
		$y_h=y-h\nu(y)$ belongs to $\Omega$.
		By the Robin boundary condition,
		\[
		u(y_h)
		=u(y)-h\partial_\nu u(y)+o(h)
		=u(y)(1+\beta h+o(h)).
		\]
		Together with the triangle inequality, this gives
		\begin{align*}
			u(y_h)e^{-q|x-y_h|}
			&\geq u(y)e^{-q|x-y|}
			(1+\beta h+o(h))e^{-qh}\\
			&=W_q(x)\bigl(1+(\beta-q)h+o(h)\bigr)\\
			&>W_q(x)
		\end{align*}
		for sufficiently small $h>0$, a contradiction.
		
		We next show that the maximizers stay uniformly away
		from $\partial\Omega$ as $x$ varies over a compact set.
		Indeed, for any compact set $K\subset\R^n$, the set
		\[
		\mathcal A_K
		:=\bigl\{(x,y)\in K\times\overline\Omega:
		W_q(x)=u(y)e^{-q|x-y|}\bigr\}
		\]
		is compact by continuity. By the preceding claim,
		its projection onto the second factor is a compact
		subset of $\Omega$ and hence has positive distance
		from $\partial\Omega$. Consequently, there exists
		$r_K>0$ such that $B_{r_K}(y)\subset\Omega$ whenever
		$x\in K$ and $y$ is a maximizer in the definition of
		$W_q(x)$.

		Fix $x\in K$ and let $y$ be such a maximizer.
		For every $\xi\in\R^n$ with $|\xi|=r<r_K$,
		the definition of $W_q$ gives
		\begin{align}
			\label{eq:translation}
			W_q(x+\xi)
			\geq u(y+\xi)e^{-q|x-y|}.
		\end{align}
		
		Let $\mathcal M_r$ denote the spherical averaging operator,
		defined by
		\[
		\mathcal M_r w(x)
		=\frac{1}{n\omega_n r^{n-1}}
		\int_{\partial B_r(x)}w\,dS.
		\]
		Since $-\Delta u=1$ in $\Omega$, the function
		\[
		z\mapsto u(z)+\frac{|z-y|^2}{2n}
		\]
		is harmonic in $B_{r_K}(y)$. Its mean value property
		therefore yields
		\[
		\mathcal M_r u(y)=u(y)-\frac{r^2}{2n}.
		\]
		Averaging \eqref{eq:translation} over $|\xi|=r$, we obtain
		\begin{align}
			\mathcal M_r W_q(x)\geq e^{-q|x-y|}
			\left(u(y)-\frac{r^2}{2n}\right)\geq W_q(x)
			-\frac{r^2}{2n}e^{-q\dist(x,\Omega)}.
			\label{eq:average}
		\end{align}
		
		We now derive the corresponding distributional inequality.
		Let $\phi\in C_c^\infty(\R^n)$ be nonnegative and take
		$K=\supp\phi$. Multiplying \eqref{eq:average} by $\phi$ and integrating
		over $\R^n$, we obtain
		\[
		-\int_{\R^n}\phi
		\frac{2n}{r^2}(\mathcal M_r W_q-W_q)\dx
		\leq
		\int_{\R^n}e^{-q\dist(x,\Omega)}\phi\dx.
		\]
		By Fubini's theorem and the symmetry of the spherical
		measure,
		\[
		\int_{\R^n}\phi\,\mathcal M_r W_q\dx
		=
		\int_{\R^n}W_q\,\mathcal M_r\phi\dx.
		\]
		Hence
		\[
		-\int_{\R^n}W_q
		\frac{2n}{r^2}(\mathcal M_r\phi-\phi)\dx
		\leq
		\int_{\R^n}e^{-q\dist(x,\Omega)}\phi\dx.
		\]
		
		By Taylor's formula and the first and second moments
		of the normalized spherical measure, we have
		\[
		\mathcal M_r\phi(x)
		=\phi(x)+\frac{r^2}{2n}\Delta\phi(x)+O(r^3),
		\]
		uniformly in $x\in\R^n$. Consequently,
		\[
		\frac{2n}{r^2}(\mathcal M_r\phi-\phi)
		\longrightarrow\Delta\phi
		\qquad\text{uniformly in }\R^n
		\text{ as }r\downarrow0.
		\]
		Since $W_q$ is bounded and
		\[
		\operatorname{supp}(\mathcal M_r\phi-\phi)
		\subset K+\overline{B_r(0)},
		\]
		we may pass to the limit to obtain
		\[
		-\int_{\R^n}W_q\Delta\phi\dx
		\leq
		\int_{\R^n}e^{-q\dist(x,\Omega)}\phi\dx.
		\]
		As $\phi$ is an arbitrary nonnegative test function,
		we conclude that
		\[
		-\Delta W_q
		\leq e^{-q\dist(\cdot,\Omega)}
		\qquad\text{in }\mathcal D'(\R^n).
		\]
		
		Finally, the kernels $e^{-q|x-y|}$ converge uniformly
		on $K\times\overline\Omega$ as $q\uparrow\beta$,
		for every compact set $K\subset\R^n$.
		Consequently, $W_q\to W$ locally uniformly.
		Passing to the limit in the distributional inequality
		for $W_q$ proves \eqref{eq:subsolution}.
	\end{proof}
	
	\section[A sharp volume estimate]{A sharp volume estimate}\label{sec:volume}
	
	We now establish the second estimate in \eqref{eq:keyestimates}. With $m_{\Omega}=R/(n\beta)$ as in \eqref{eq:constants}, let $E=\{x\in\mathbb R^n:W(x)>m_{\Omega}\}$. Rather than estimating $|E|$ directly, we first derive a sharp bound for the volume of its parallel set $E+B_{\beta^{-1}}$.
	
	Using the ABP method, we show that $E+B_{\beta^{-1}}$ is contained in the
	image of a subset of $\Omega$ under the gradient of a suitable function.
	The torsion equation, the arithmetic--geometric mean inequality and the
	area formula then give $|E+B_{\beta^{-1}}|\le |B_{R+\beta^{-1}}|$.
	The desired estimate $|E|\le|\Omega|$ then follows from the Brunn--Minkowski inequality.
	
	\begin{proposition}\label{prop:volume}
		Let $\Omega\subset\R^n$, $n\geq2$, be a nonempty bounded
		open set with boundary of class $C^{2,\alpha}$ for some
		$\alpha\in(0,1)$, and let $\beta>0$.
		Write $u=u_{\beta,\Omega}$, $R=(|\Omega|/\omega_n)^{1/n}$, and
		$m_{\Omega}=R/(n\beta)$. Define
		\[
		W(x)=\max_{y\in\overline\Omega}
		u(y)e^{-\beta|x-y|},\qquad
		E=\{x\in\R^n:W(x)>m_{\Omega}\}.
		\]
		Then
		\begin{equation}\label{eq:parallel}
			|E+B_{\beta^{-1}}|\le |B_{R+\beta^{-1}}|,
			\qquad |E|\le |\Omega|.
		\end{equation}
	\end{proposition}
	
	\begin{remark}
		In applying the ABP method (see \cite{Cabre,CRS} for related
		applications), the main point is to choose, for each $z\in E+B_{\beta^{-1}}$,
		an auxiliary function $F_z$ whose maximum is attained in $\Omega$.
		The definition of $W$ ensures that $\max_{\overline\Omega}F_z>1/2$,
		whereas the Robin boundary condition implies that any boundary maximizer
		would have value at most $1/2$. The proof then uses the area formula
		and the arithmetic--geometric mean inequality to estimate $|E+B_{\beta^{-1}}|$.
	\end{remark}
	
	\begin{proof}
		If $E=\varnothing$, both conclusions are immediate. Fix
		$z\in E+B_{\beta^{-1}}$. There exist $x\in E$ and
		$y\in\overline\Omega$ such that $|z-x|<\beta^{-1}$ and
		\[
		W(x)=u(y)e^{-\beta|x-y|}>m_{\Omega}.
		\]
		Setting $s=\beta|x-y|$, we have
		$u(y)/m_{\Omega}>e^s$ and $\beta|z-y|<1+s$.
		Consider the auxiliary function
		\[
		F_z(p)=\frac{u(p)}{m_{\Omega}}
		-\frac{\beta^2}{2}|z-p|^2,
		\qquad p\in\overline\Omega.
		\]
		The elementary inequality $e^s\ge1+s+s^2/2$ for $s\ge0$ gives
		\begin{equation}\label{eq:threshold}
			\max_{\overline\Omega}F_z
			\ge F_z(y)
			>e^s-\frac{(1+s)^2}{2}
			\ge\frac12.
		\end{equation}
		
		We claim that every maximizer of $F_z$ lies in $\Omega$.
		Indeed, if $p\in\partial\Omega$ were a maximizer, then
		$\partial_\nu F_z(p)\ge0$. By the Robin boundary condition,
		\[
		0\le\partial_\nu F_z(p)
		=-\frac{\beta u(p)}{m_{\Omega}}
		+\beta^2(z-p)\cdot\nu(p),
		\]
		so $u(p)/m_{\Omega}\le a$, where $a=\beta|z-p|$.
		Consequently,
		\[
		F_z(p)=\frac{u(p)}{m_{\Omega}}-\frac{a^2}{2}
		\le a-\frac{a^2}{2}\le\frac12,
		\]
		contradicting \eqref{eq:threshold}. Thus a maximizer
		$p\in\Omega$ exists. At such a point,
		$\nabla F_z(p)=0$ and $D^2F_z(p)\preceq0$. Defining
		\[
		T(p)=p-\frac{n}{R\beta}\nabla u(p),
		\qquad
		A=\{p\in\Omega:DT(p)\succeq0\},
		\]
		we obtain
		\[
		z=T(p),\qquad
		DT(p)=-\beta^{-2}D^2F_z(p)\succeq0.
		\]
		Since $z\in E+B_{\beta^{-1}}$ was arbitrary, we have
		\begin{equation}\label{eq:cover}
			E+B_{\beta^{-1}}\subset T(A).
		\end{equation}
		
		The equation $-\Delta u=1$ and the identity
		$m_{\Omega}=R/(n\beta)$ imply that
		\[
		\tr DT
		=n-\frac{n}{R\beta}\Delta u
		=n\left(1+\frac{1}{R\beta}\right).
		\]
		On $A$, the matrix $DT$ is symmetric and positive semidefinite.
		The arithmetic--geometric mean inequality for its eigenvalues
		therefore yields
		\[
		0\le\det DT(p)\le
		\left(\frac{\tr DT(p)}n\right)^n
		=\left(1+\frac{1}{R\beta}\right)^n
		\qquad(p\in A).
		\]
		Since $u\in C^{2,\alpha}(\overline\Omega)$, the map $T$ is
		$C^1$ on $\Omega$ and $A$ is relatively closed in $\Omega$.
		Applying the area formula
		\cite[Chapter~8]{Maggi} to the compact sets
		$A_j=\{p\in A:\dist(p,\partial\Omega)\ge1/j\}$ and letting $j\to\infty$
		gives
		\[
		|T(A)|\le\int_A|\det DT(p)|\,dp.
		\]
		Together with \eqref{eq:cover}, this yields
		\[
		|E+B_{\beta^{-1}}|
		\le|T(A)|
		\le\int_A\det DT(p)\,dp
		\le\left(1+\frac{1}{R\beta}\right)^n|\Omega|
		=|B_{R+\beta^{-1}}|.
		\]
		
		Finally, $E$ is open by continuity of $W$ and bounded because
		$W(x)\le \|u\|_{L^\infty(\Omega)}e^{-\beta\dist(x,\Omega)}$.
		The Brunn--Minkowski inequality (see, for instance, the survey \cite{Gardner}) implies
		\[
		|E|^{1/n}+|B_{\beta^{-1}}|^{1/n}
		\le |E+B_{\beta^{-1}}|^{1/n}
		\le |B_{R+\beta^{-1}}|^{1/n}.
		\]
		Since $|B_r|^{1/n}=\omega_n^{1/n}r$, we conclude that
		$|E|^{1/n}\le\omega_n^{1/n}R$, or equivalently
		$|E|\le|\Omega|$.
	\end{proof}
	
	\begin{remark}
		Both bounds in \eqref{eq:parallel} are attained when $\Omega=B_R$.
		Indeed, $u=v>m_{\Omega}$ in $B_R$, so $B_R\subset E$.
		The volume bound $|E|\le|B_R|$, together with the openness of
		$E$, implies $E=B_R$. Hence $E+B_{\beta^{-1}}=B_{R+\beta^{-1}}$.
		In this case $\nabla u(p)=-p/n$, so that
		$T(p)=(1+1/(R\beta))p$.
	\end{remark}

	\begin{proof}[Proof of the comparison in Theorem~\ref{thm:main}
		for open sets with $C^{2,\alpha}$ boundary]
		Let $u=u_{\beta,\Omega}$ and let $W$ be the majorant defined
		in \eqref{eq:majorant}.
		By Lemma~\ref{lem:majorant}, $W$ is Lipschitz,
		$W\ge u$ in $\Omega$, $W(x)\to0$ as $|x|\to\infty$,
		and
		\[
		-\Delta W\le1
		\quad\text{in }\mathcal D'(\R^n).
		\]
		Moreover, Proposition~\ref{prop:volume} gives
		\[
		|\{W>m_\Omega\}|\le|\Omega|.
		\]
		Thus all the hypotheses of Lemma~\ref{lem:reduction}
		are satisfied with $D=\Omega$, $f=u$, and
		$a=m_\Omega$. Applying that lemma yields
		\eqref{eq:goal}, as desired.
	\end{proof}
	
	
	\section{Extension to Lipschitz open sets}\label{sec:lipschitz}
	
	It remains to remove the $C^{2,\alpha}$ assumption on $\partial\Omega$. We approximate $\Omega$ from outside by open sets with smooth boundary, apply the comparison to these
	sets, and pass to the limit using the domain perturbation results for
	Robin problems in \cite{Daners2008}.
	
	\begin{proof}[Completion of the proof of Theorem~\ref{thm:main}]
		By \cite[Theorem~8.3.1 and Remark~8.3.2]{Daners2008},
		there exists a sequence of bounded open sets $\Omega_j$
		with $C^\infty$ boundary such that
		\[
		\Omega\subset\Omega_j,
		\qquad |\Omega_j\setminus\Omega|\to0,
		\]
		and the ratios of the surface Jacobians in the local graph
		representations of $\partial\Omega_j$ and $\partial\Omega$ converge to one
		in the sense required by \cite[Theorem~6.5.1]{Daners2008}.
		If $\Omega$ is disconnected, the local Lipschitz graph property and
		compactness of $\partial\Omega$ give finitely many connected components
		with disjoint closures. We then take the union of smooth approximations
		of the components in disjoint neighbourhoods and apply resolvent
		convergence componentwise.
		
		Since $\beta>0$, zero belongs to the resolvent set of
		the Robin Laplacian on $\Omega$. Let
		$\mathcal R_j(\lambda)$ and $\mathcal R(\lambda)$ denote
		the Robin resolvents on $\Omega_j$ and $\Omega$,
		respectively, regarded as operators on $L^2(\R^n)$ by restricting
		the right-hand sides to the respective open sets and extending
		the solutions by zero.
		By \cite[Theorem~6.5.1]{Daners2008}, applied with
		$p=q=2$ and $\lambda=0$, we have
		\[
		\|\mathcal R_j(0)-\mathcal R(0)\|_{L^2\to L^2}
		\longrightarrow 0.
		\]
		Set $f_j=\mathbf{1}_{\Omega_j}$ and
		$f=\mathbf{1}_{\Omega}$. Since $\Omega\subset\Omega_j$,
		\[
		\|f_j-f\|_{L^2(\R^n)}^2
		=|\Omega_j\setminus\Omega|\longrightarrow0.
		\]
		Writing
		\[
		\widetilde u_j=\mathcal R_j(0)f_j,
		\qquad
		\widetilde u=\mathcal R(0)f,
		\]
		where $\widetilde u_j$ and $\widetilde u$ are the
		zero extensions of $u_j=u_{\beta,\Omega_j}$ and
		$u=u_{\beta,\Omega}$, respectively, we obtain
		\[
		\begin{aligned}
			\|\widetilde u_j-\widetilde u\|_{L^2(\R^n)}
			&\le
			\|\mathcal R_j(0)-\mathcal R(0)\|_{L^2\to L^2}
			\|f_j\|_{L^2(\R^n)}\\
			&\quad+
			\|\mathcal R(0)\|_{L^2\to L^2}
			\|f_j-f\|_{L^2(\R^n)}
			\longrightarrow0.
		\end{aligned}
		\]
		Passing to a subsequence, we may assume that the
		convergence holds almost everywhere in $\R^n$.

		Set $R_j=(|\Omega_j|/\omega_n)^{1/n}$. Then $R_j\to R$.
		By Fatou's lemma, the comparison already established
		for open sets with smooth boundary, and \eqref{eq:distribution}, we have
		\[
		\mu_u(t)
		\leq\liminf_{j\to\infty}\mu_{u_j}(t)
		\leq\liminf_{j\to\infty}G_{R_j}(t)
		=G_R(t)
		\qquad\text{for all }t\geq0.
		\]
		This proves \eqref{eq:goal}, and hence \eqref{eq:main}.
		
		If $\Omega$ is a ball, equality follows from translation invariance and
		rearrangement. Conversely, suppose $u^\sharp=v$ a.e.\ in $B_R$.
		Since $v\ge m_\Omega$, equimeasurability gives $u\ge m_\Omega$ a.e.\
		in $\Omega$. Taking traces, we obtain $\Tr u\ge m_\Omega$ a.e.\ on
		$\partial\Omega$. Testing \eqref{eq:weak} with $\varphi=1$ now yields
		\[
		|\Omega|=\beta\int_{\partial\Omega}\Tr u\dS
		\ge \beta m_\Omega P(\Omega)=\frac{R}{n}P(\Omega).
		\]
		As $|\Omega|=(R/n)P(B_R)$, it follows that $P(\Omega)\le P(B_R)$.
		The isoperimetric inequality forces equality, so $\Omega$ agrees with
		a translate of $B_R$ up to a null set. These two open sets have the same
		closure, and each is the interior of its closure because its boundary
		is locally a Lipschitz graph with the open set on one side. Hence
		$\Omega$ is a ball.
	\end{proof}
	
	\begin{proof}[Proof of Corollary~\ref{cor:lp}]
		This follows from \eqref{eq:main} and the preservation
		of $L^p$ norms under Schwarz rearrangement.
	\end{proof}

	\begin{proof}[Proof of Corollary~\ref{cor:general-l1}]
		Write $u=u_{\beta,\Omega}$ and $v=u_{\beta,B_R}$ for the Robin
		torsion functions. By symmetry of the Robin bilinear form, testing
		the weak equations for $u_f$ and $u$ against each other gives
		$\int_\Omega u_f\dx=\int_\Omega fu\dx$. The same argument on $B_R$
		gives $\int_{B_R}v_{f^\sharp}\dx=\int_{B_R}f^\sharp v\dx$.
		By the Hardy--Littlewood inequality and \eqref{eq:main},
		\[
		\int_\Omega fu\dx
		\leq\int_{B_R}f^\sharp u^\sharp\dx
		\leq\int_{B_R}f^\sharp v\dx.
		\]
		Both $u_f$ and $v_{f^\sharp}$ are nonnegative by the weak maximum
		principle, so the comparison of their integrals gives the claimed
		$L^1$ inequality.
	\end{proof}
	
	\section*{Statement on the use of AI tools}
	During the preparation of this manuscript, the authors used ChatGPT (OpenAI)
	to improve the language and exposition and to explore and refine possible
	mathematical arguments. All mathematical statements, proofs, and computations in the final manuscript were independently verified by the authors, who take full responsibility for the article.


\begin{thebibliography}{99}
		\footnotesize
		\hypersetup{urlcolor=black}
		\setlength{\itemsep}{0pt}
		\setlength{\parsep}{0pt}
		
		\bibitem{ACNT}
		A.~Alvino, F.~Chiacchio, C.~Nitsch and C.~Trombetti,
		\href{https://doi.org/10.1016/j.matpur.2020.12.003}{Sharp estimates for
			solutions to elliptic problems with mixed boundary conditions},
		\emph{J. Math. Pures Appl. (9)} \textbf{152} (2021), 251--261.
		
		\bibitem{ACNT23}
		A.~Alvino, F.~Chiacchio, C.~Nitsch and C.~Trombetti,
		\href{https://doi.org/10.1007/s10231-023-01313-2}{Weighted symmetrization
			results for a problem with variable Robin parameter},
		\emph{Ann. Mat. Pura Appl. (4)} \textbf{202} (2023), 2073--2089.
		
		\bibitem{ALT1986}
		A.~Alvino, P.-L.~Lions and G.~Trombetti,
		\href{https://doi.org/10.1017/S0308210500014475}{A remark on comparison
			results via symmetrization},
		\emph{Proc. Roy. Soc. Edinburgh Sect. A} \textbf{102} (1986), 37--48.
		
		\bibitem{ALT1991}
		A.~Alvino, P.-L.~Lions and G.~Trombetti,
		Comparison results for elliptic and parabolic equations via symmetrization:
		a new approach,
		\emph{Differential Integral Equations} \textbf{4} (1991), 25--50.
		
		\bibitem{ANT}
		A.~Alvino, C.~Nitsch and C.~Trombetti,
		\href{https://doi.org/10.1002/cpa.22090}{A Talenti comparison result for
			solutions to elliptic problems with Robin boundary conditions},
		\emph{Comm. Pure Appl. Math.} \textbf{76} (2023), 585--603.
		
		\bibitem{ATDL1996}
		A.~Alvino, G.~Trombetti, J.~I.~D\'iaz and P.-L.~Lions,
		Elliptic equations and Steiner symmetrization,
		\emph{Comm. Pure Appl. Math.} \textbf{49} (1996), 217--236.
		
		\bibitem{ALT}
		A.~Alvino, G.~Trombetti and P.-L.~Lions,
		\href{https://doi.org/10.1016/S0294-1449(16)30303-1}{Comparison results for
			elliptic and parabolic equations via Schwarz symmetrization},
		\emph{Ann. Inst. H. Poincar\'e Anal. Non Lin\'eaire} \textbf{7} (1990), 37--65.
		
		\bibitem{ABCMP}
		V.~Amato, R.~Barbato, S.~Cito, A.~L.~Masiello and G.~Paoli,
		\href{https://doi.org/10.1007/s10231-026-01722-z}{A quantitative
			Talenti-type comparison result with Robin boundary conditions},
		\emph{Ann. Mat. Pura Appl. (4)} (2026), published online.
		
		\bibitem{AGM}
		V.~Amato, A.~Gentile and A.~L.~Masiello,
		\href{https://doi.org/10.1007/s10231-021-01153-y}{Comparison results for
			solutions to $p$-Laplace equations with Robin boundary conditions},
		\emph{Ann. Mat. Pura Appl. (4)} \textbf{201} (2022), 1189--1212.
		
		\bibitem{Bandle}
		C.~Bandle,
		\emph{Isoperimetric Inequalities and Applications},
		Monographs and Studies in Mathematics, vol.~7, Pitman, Boston, 1980.
		
		\bibitem{BS}
		L.~Barbato and F.~Salerno,
		\href{https://doi.org/10.1016/j.jmaa.2026.130847}{Talenti comparison
			results for solutions to $p$-Laplace equation on multiply connected domains},
		\emph{J. Math. Anal. Appl.} \textbf{564} (2026), Paper No.~130847.
		
		
		\bibitem{BucurGiacominiFK}
		D.~Bucur and A.~Giacomini,
		\href{https://doi.org/10.1007/s00205-015-0872-z}
		{Faber--Krahn inequalities for the Robin-Laplacian:
			a free discontinuity approach},
		\emph{Arch. Ration. Mech. Anal.} \textbf{218} (2015),
		757--824.
		
		
		\bibitem{BucurGiacominiSV}
		D.~Bucur and A.~Giacomini,
		\href{https://doi.org/10.1007/s00032-015-0243-0}{The Saint-Venant
			inequality for the Laplace operator with Robin boundary conditions},
		\emph{Milan J. Math.} \textbf{83} (2015), 327--343.
		
		\bibitem{Cabre}
		X.~Cabr\'e,
		\href{https://doi.org/10.1007/s11401-016-1067-0}{Isoperimetric, Sobolev,
			and eigenvalue inequalities via the Alexandroff--Bakelman--Pucci method:
			a survey},
		\emph{Chinese Ann. Math. Ser. B} \textbf{38} (2017), 201--214.
		
		\bibitem{CRS}
		X.~Cabr\'e, X.~Ros-Oton and J.~Serra,
		\href{https://doi.org/10.4171/JEMS/659}{Sharp isoperimetric inequalities
			via the ABP method},
		\emph{J. Eur. Math. Soc.} \textbf{18} (2016), 2971--2998.
		
		\bibitem{CNT}
		A.~Celentano, C.~Nitsch and C.~Trombetti,
		\href{https://doi.org/10.1016/j.na.2025.113864}{A Talenti comparison result
			for a class of Neumann boundary value problems},
		\emph{Nonlinear Anal.} \textbf{261} (2025), Paper No.~113864.
		
		\bibitem{CGNT}
		F.~Chiacchio, N.~Gavitone, C.~Nitsch and C.~Trombetti,
		\href{https://doi.org/10.1007/s11118-022-09995-8}{Sharp estimates for the
			Gaussian torsional rigidity with Robin boundary conditions},
		\emph{Potential Anal.} \textbf{59} (2023), 1107--1116.
		
		\bibitem{Daners2008}
		D.~Daners,
		\href{https://doi.org/10.1016/S1874-5733(08)80018-6}{Domain perturbation
			for linear and semi-linear boundary value problems},
		in \emph{Handbook of Differential Equations: Stationary Partial Differential
			Equations}, vol.~VI, Elsevier, Amsterdam, 2008, pp.~1--81.
		
		\bibitem{Gardner}
		R.~J.~Gardner,
		\href{https://doi.org/10.1090/S0273-0979-02-00941-2}{The Brunn--Minkowski
			inequality},
		\emph{Bull. Amer. Math. Soc. (N.S.)} \textbf{39} (2002), 355--405.
		
		\bibitem{GT}
		D.~Gilbarg and N.~S.~Trudinger,
		\href{https://doi.org/10.1007/978-3-642-61798-0}{\emph{Elliptic Partial
				Differential Equations of Second Order}},
		Classics in Mathematics, Springer, Berlin, 2001.
		
		\bibitem{KawohlBook}
		B.~Kawohl,
		\href{https://doi.org/10.1007/BFb0075060}{\emph{Rearrangements and
				Convexity of Level Sets in PDE}},
		Lecture Notes in Mathematics, vol.~1150, Springer, Berlin, 1985.
		
		\bibitem{Kesavan}
		S.~Kesavan,
		\href{https://doi.org/10.1142/6071}{\emph{Symmetrization and Applications}},
		World Scientific, Hackensack, NJ, 2006.
		
		\bibitem{LiYang}
		Q.~Li and H.~Yang,
		\href{https://arxiv.org/abs/2307.09303v3}{Heat transfer shape optimization:
			stability and non-optimality of the ball},
		arXiv:2307.09303v3 (2025).
		
		\bibitem{Maggi}
		F.~Maggi,
		\href{https://doi.org/10.1017/CBO9781139108133}{\emph{Sets of Finite
				Perimeter and Geometric Variational Problems: An Introduction to
				Geometric Measure Theory}},
		Cambridge Studies in Advanced Mathematics, vol.~135,
		Cambridge University Press, Cambridge, 2012.
		
		\bibitem{MP}
		A.~L.~Masiello and G.~Paoli,
		\href{https://doi.org/10.1007/s12220-023-01202-3}{A rigidity result
			for the Robin torsion problem},
		\emph{J. Geom. Anal.} \textbf{33} (2023), Paper No.~149.
		
		\bibitem{Sannipoli}
		R.~Sannipoli,
		\href{https://doi.org/10.1016/j.na.2021.112615}{Comparison results for
			solutions to the anisotropic Laplacian with Robin boundary conditions},
		\emph{Nonlinear Anal.} \textbf{214} (2022), Paper No.~112615.
		
		\bibitem{Talenti}
		G.~Talenti,
		\href{https://www.numdam.org/item/ASNSP_1976_4_3_4_697_0/}{Elliptic
			equations and rearrangements},
		\emph{Ann. Scuola Norm. Sup. Pisa Cl. Sci. (4)} \textbf{3} (1976), 697--718.
		
		\bibitem{Talenti79}
		G.~Talenti,
		\href{https://doi.org/10.1007/BF02411942}{Nonlinear elliptic equations,
			rearrangements of functions and Orlicz spaces},
		\emph{Ann. Mat. Pura Appl. (4)} \textbf{120} (1979), 159--184.
		
		\bibitem{Talenti85}
		G.~Talenti,
		Linear elliptic P.D.E.'s: level sets, rearrangements and a priori estimates
		of solutions,
		\emph{Boll. Un. Mat. Ital. B (6)} \textbf{4} (1985), 917--949.
		
	\end{thebibliography}
\end{document}